\documentclass[11pt,letterpaper]{article}
\usepackage[T1]{fontenc}
\usepackage{lmodern}
\usepackage[margin=0.9in]{geometry}
\usepackage{amsmath,amssymb,amsthm,mathtools}
\usepackage{microtype,booktabs,needspace,array}
\usepackage{graphicx,tikz}
\usepackage[font=small,labelfont=bf,margin=8pt]{caption}
\usepackage[numbers,sort&compress]{natbib}
\usepackage[hidelinks,linktoc=all]{hyperref}
\usepackage{bookmark}
\newtheorem{theorem}{Theorem}[section]
\newtheorem{lemma}[theorem]{Lemma}
\newtheorem{proposition}[theorem]{Proposition}
\newcommand{\Z}{\mathbb Z}
\newcommand{\R}{\mathbb R}
\newcommand{\Vol}{\operatorname{Vol}}
\usetikzlibrary{decorations.pathreplacing,arrows.meta,plotmarks}
\definecolor{inkblue}{HTML}{135979}
\definecolor{inkrust}{HTML}{A54428}
\hypersetup{pdftitle={The shifted volume conjecture for cables of connected sums of figure-eight knots},pdfauthor={Pratik Roy},bookmarksnumbered=true,bookmarksdepth=2}

\newcommand{\VJ}{\Vol_{\rm JSJ}}
\newcommand{\rate}{\mathcal V}
\newcommand{\NN}{\mathcal N}
\newcommand{\intr}{\sum_{|a|<w}}
\newcommand{\doi}[1]{\href{https://doi.org/#1}{doi:\,\nolinkurl{#1}}}
\title{\huge Proof of a shifted volume conjecture\\ for cables of connected sums of figure-eight knots}
\author{Pratik Roy\footnote{\href{mailto:roy.pratik92@gmail.com}{\texttt{roy.pratik92@gmail.com}}}\\[4pt]
  \normalsize Institute of Mathematics, University of Warsaw, 
Banacha 2, 02-097 Warsaw, Poland}
\date{}

\begin{document}
\maketitle

\begin{abstract}
Cables of connected sums of two or more figure-eight knots give counterexamples to the all-knot volume conjecture at the usual root of unity. We prove that the phase proposed by Hughes et al.\ recovers the full volume for this family. Let $K$ be a fixed cable of winding number at least two whose companion is a connected sum of $b\geq1$ figure-eight knots. Its reduced colored Jones polynomial satisfies
\[
 \lim_{N\to\infty}\frac{2\pi}{N}\log |J_N(K;q_N^*)|
       = b\,\Vol(S^3\setminus 4_1),\qquad
 q_N^*=\exp\left(2\pi i\frac{N+1}{N(N+2)}\right).
\]
\end{abstract}

\clearpage

\section{Introduction}\label{sec:intro}

The volume conjecture relates the asymptotic behavior of the colored Jones polynomial of a knot to the geometry of its complement. Let $J_N(K;q)$ be the zero-framed colored Jones polynomial of a knot $K$ in $S^3$, reduced so that the unknot has value one. The color $N$ is the dimension of the representation. For a hyperbolic knot $K$, the volume conjecture predicts that
\[
\lim_{N\to\infty}\frac{2\pi}{N}
\log\left|J_N\left(K;e^{2\pi i/N}\right)\right|
=\Vol(S^3\setminus K).
\]
Thus the exponential growth rate of a sequence of quantum invariants recovers the hyperbolic volume of the knot complement.

For an arbitrary knot, the complement need not admit a complete hyperbolic structure of finite volume. Its JSJ decomposition, however, separates the knot exterior into hyperbolic and Seifert fibered pieces. Let $\VJ(K)$ denote the sum of the volumes of the hyperbolic pieces. Equivalently, $\VJ(K)$ is the simplicial volume of the knot exterior multiplied by the volume of a regular ideal tetrahedron. For a hyperbolic knot, this reduces to $\Vol(S^3\setminus K)$.

To state the conjecture in this generality, write
\begin{equation}\label{rate}
\zeta_N=e^{2\pi i/N},\qquad
\rate_N(K;q)=\frac{2\pi}{N}\log|J_N(K;q)|,
\qquad \log 0=-\infty.
\end{equation}
Murakami and Murakami \cite[Conjecture~5.1]{MM} conjectured that for every knot $K$ in $S^3$,
\[
\lim_{N\to\infty}\rate_N(K;\zeta_N)=\VJ(K).
\]

The validity of this conjecture depends sensitively on the choice of the evaluation point. In this paper we study a family of knots for which three nearby points on the unit circle give markedly different asymptotic behavior. At the usual root $\zeta_N$, the exponential growth rate can depend on the arithmetic of the color $N$. At the neighboring root $\zeta_{N+1}$, the colored Jones polynomial is identically one. Yet an angular displacement of order $N^{-3}$ from $\zeta_{N+1}$ restores the full geometric volume.

Let $E=4_1$ be the figure-eight knot, with $V=\Vol(S^3\setminus E)=2.029883\ldots$. We consider the family of cables of connected sums of $E$,
\begin{equation}\label{family}
 K=C_{p,w}(E^{\# b}),\qquad b\ge1,\qquad w\ge2,\qquad \gcd(p,w)=1 ,
\end{equation}
where $p,w,b$ are fixed integers. The companion $E^{\# b}$ is the connected sum of $b$ copies of $E$. The cable follows $p$ meridians and $w$ preferred longitudes on the companion torus, so the second parameter is the winding number. The cable space and, when $b>1$, the composing space are Seifert fibered. The $b$ figure-eight exteriors supply all the hyperbolic pieces \cite{Bud}. Thus $\VJ(K)=bV$.

For $b\ge2$, Hang \cite[Theorem~1 and Corollary~2]{Hang} proved
\[
 \lim_{\substack{N\to\infty\\ \gcd(N,2w)=1}}\rate_N(K;\zeta_N)=bV,
 \qquad
 \limsup_{\substack{N\to\infty\\ \gcd(N,w)>1}}\rate_N(K;\zeta_N)\le V .
\]
For example, with $w=b=2$ the odd colors recover $2V$, while the even colors give at most $V$ in the limit superior. We consider this example in Section~\ref{sec:example}. For the ordinary phase with $w=2$ and $b=1$, see L\^e and Tran \cite[Theorem~4]{LT}.

Put $L=N+1$. At the neighboring root the symmetry principle \cite{Le2016} gives, for every knot,
\begin{equation}\label{trivial}
J_N(K;\zeta_L)=J_{L-N}(K;\zeta_L)=1.
\end{equation}
Motivated by machine learning experiments on hyperbolic knots up to 15 crossings, Hughes et al.~\cite{HJ} proposed a different phase for the volume conjecture. With $L=N+1$, consider
\begin{equation}\label{star}
 q_N^*=\exp\left(2\pi i\frac{N+1}{N(N+2)}\right)
      =\exp\left(\frac{2\pi i}{L-1/L}\right)
      =\zeta_L\exp\left(\frac{2\pi i}{L(L^2-1)}\right).
\end{equation}
The angular displacement of $q_N^*$ from the usual root $\zeta_N$ is of order $N^{-2}$, whereas its displacement from the neighboring root $\zeta_L$ is of order $N^{-3}$.
This closer proximity of $q_N^*$ to $\zeta_L$ suggests studying the shifted phase as a perturbation of the denominator $L$ while keeping the color $N$ fixed. Introduce a real parameter $x$ with $N+x>0$ and write
\begin{equation}\label{pert}
q_N(x)=\exp\left(\frac{2\pi i}{N+x}\right).
\end{equation}
Then $q_N(0)=\zeta_N$, $q_N(1)=\zeta_L$, $q_N(1-1/L)=q_N^*$, and the change in angle from $\zeta_L$ is $2\pi(1-x)/(L(N+x))$.
In particular, any sequence of perturbations $x=x_N$ satisfying $L(1-x_N)\to\rho\ne0$ produces an angular displacement of the same order as that of $q_N^*$ from $\zeta_L$. This parametrization allows us to study the proposed phase within a larger class of perturbations. For the proposed phase, $x=1-1/L,\rho=1$.

\begin{theorem}[Shifted volume limit]\label{main}
For every fixed knot in \eqref{family},
\begin{equation}\label{result}
 \lim_{N\to\infty}\rate_N(K;q_N^*)=bV=\VJ(K).
\end{equation}
More generally, let $x_N$ be real with $L(1-x_N)\to\rho\in\R\setminus\{0\}$. 
Then the limit in \eqref{result} holds with $q_N(x_N)$ in place of $q_N^*$ for every nonzero real algebraic $\rho$. If $b$ is even or $b\in\{1,3\}$, it holds for every nonzero real $\rho$. For odd $b\ge5$, the proof leaves at most finitely many nonzero real values of $\rho$ undecided for each fixed $p,w,b$.
\end{theorem}

\paragraph{Outline of the paper}
Section~\ref{sec:estimates} introduces the cabling formula and
establishes uniform estimates for the contributions of the companion
colors. For $q_N^*$ the shift $x=1-1/L$ approaches a zero of
$\sin(\pi x)/(\pi x)$ in the fixed-shift formula of Wong and Au
\cite{WA}. We therefore analyze the sine
products directly, first at the neighboring root and then under
the perturbation of the phase.
Section~\ref{sec:colors} settles $b=1$ and shows that for $b\ge2$ a multiple of $L$, when present, dominates the sum. When all multiples are missed, Section~\ref{sec:cancel} obtains a lower bound from an omitted term, tracking it through order $1/L$ for odd $b\ge3$. Section~\ref{sec:example} compares the two parities of $N$ at winding two.

\section{The cabling formula and uniform estimates}
\label{sec:estimates}

Fix the cable color $N$ and recall that $L=N+1$. We shall encounter
two sums. For each signed companion color $n$, the figure-eight
polynomial at color $|n|$ is a sum of products indexed by an
integer $\ell$. The cabling formula then sums over $n$ with complex
weights. In this section we estimate the first sum uniformly in
$n$. Sections~\ref{sec:colors} and~\ref{sec:cancel} treat
cancellation in the second.

\subsection{The cabling sum and the omitted color}\label{sec:finite}

Since the cabling formula involves fractional powers of $q$, we adopt the convention
\[
q_N(x)^r=\exp\left(\frac{2\pi i r}{N+x}\right),
\qquad r\in\mathbb Q.
\]
Put
\begin{equation}\label{B}
s_x(j)=2\sin\left(\frac{\pi j}{N+x}\right),\qquad B_j(x)=\frac L{2\pi}s_x(j),\qquad
Y_j(x)=B_j(x)J_{|j|}(E;q_N(x))\quad(j\ne0).
\end{equation}
Both $B_j$ and $Y_j$ are odd in $j$. We suppress the argument $x$ when it is clear. For $m>0$ the Habiro--L\^e formula \cite[Eq.~(3.1)]{Mur} gives
\begin{equation}\label{hab}
J_m(E;q)=\sum_{\ell=0}^{m-1}\prod_{r=1}^{\ell}
(q^m+q^{-m}-q^r-q^{-r}).
\end{equation}
At $q=q_N(x)$ each factor equals $-s_x(m-r)s_x(m+r)$.
The indices run on both sides of $m$, leaving out $m$ itself.
Multiplying by $B_m$ supplies the missing sine, so the resulting
product runs over a single interval. Thus
\begin{equation}\label{interval}
Y_m=\sum_{\ell=0}^{m-1}U_\ell,\qquad
U_\ell=\frac L{2\pi}(-1)^\ell\prod_{j=m-\ell}^{m+\ell}s_x(j).
\end{equation}
For $m=N=L-1$, every term with $\ell>0$ contains $s_x(L)$, which vanishes at $x=1$.

The cabling formula expresses the colored Jones polynomial of the cable
at color $N$ in terms of the invariants of its companion at the signed
colors $n=1+2wk$, where $k$ runs from $-(N-1)/2$ to $(N-1)/2$ in
unit steps. Writing $k=j-L/2$ and setting $n_0=1-wL$, the set of
companion colors and the corresponding weights take the form
\begin{align}
\NN&=\{n_0+2wj:1\le j\le L-1\},\label{colors}\\
W_n(x)&=\exp\left(\frac{\pi i p}{2w(N+x)}
\big(n^2-1-w^2(N^2-1)\big)\right).\label{weights}
\end{align}
Thus the colors form an arithmetic progression with common difference
$2w$, ending at $c=1+w(L-2)$. The index $j=0$ corresponds to the
omitted color $n_0$, whose significance will become apparent below.

The zero-framed cabling formula \cite[Theorem~1]{vdV}, in the form
of \cite[Eq.~(7)]{Hang}, gives
\begin{equation}\label{cable}
B_NJ_N(K;q_N(x))=\sum_{n\in\NN}W_n(x)B_nJ_{|n|}(E;q_N(x))^b.
\end{equation}
Here the power $b$ follows from multiplicativity under connected sum,
while the sign of a negative color is incorporated through
$B_{-n}=-B_n$. Whenever all $B_n$ in the sum are nonzero, we may
rewrite \eqref{cable} as
\begin{equation}\label{Ysum}
B_NJ_N(K;q_N(x))=\sum_{n\in\NN}W_n(x)\frac{Y_n^b}{B_n^D},
\qquad D=b-1.
\end{equation}
The denominator in \eqref{Ysum} explains the distinction between
one and several figure-eight summands. For $b=1$ it disappears.
For $b\ge2$ a small $B_n$ can give one color a decisive advantage.
Since $B_n(1)$ vanishes at multiples of $L$, we shall estimate
$Y_n$ in terms of the distance from $n$ to the nearest multiple
of $L$.

The choice of indexing in \eqref{colors} is motivated by an exact
cancellation at the neighboring root. At $x=1$ the sum in
\eqref{cable} equals $B_N(1)=B_1(1)$ by \eqref{trivial}. On the other
hand, since $|n_0|=wL-1$, every nonconstant summand in
\eqref{hab} contains the vanishing factor $s_1(wL)$. Hence
$J_{|n_0|}(E;\zeta_L)=1$, and the contribution of the omitted color is
\[
W_{n_0}(1)B_{n_0}(1)
=(-1)^{p(w-1)+w}B_1(1)=-B_1(1),
\]
where the last equality follows from $\gcd(p,w)=1$. Thus at $x=1$
adjoining $n_0$ makes the sum in \eqref{cable} vanish exactly.
At the shifted phase we use the same gap in a different way.
Writing a color as $n=aL+h$, we see that $n_0=-wL+1$
corresponds to $(a,h)=(-w,1)$. In Section~\ref{sec:cancel} we
identify the effect of this missing offset in the asymptotic
expansion of the shifted sum.

\subsection{The peak and overlap of the sine products}\label{sec:sine}

We now consider
an individual companion color $m=|n|$ for $n\in\NN$. Since the sine factors $s_1(j)$
vanish at multiples of $L$, it is natural to write
\[
m=aL+h,\qquad |h|\le L/2,
\]
where $aL$ is a nearest multiple of $L$ to $m$ and $h$ is the
corresponding offset.

With $\ell$ as in \eqref{interval}, suppose
that $aL$ is the only multiple of $L$ in $[m-\ell,m+\ell]$. The factor
$s_1(aL)$ vanishes. To understand what happens
when $x$ moves away from $1$, we first estimate the product of the
remaining factors at $x=1$.

For $0\le j<L$ put
\[
 S_j=\prod_{r=1}^j 2\sin(\pi r/L),\qquad S_0=1,
\]
and set $S_j=0$ otherwise. There are $\ell-h$ factors to the left
of $aL$ and $\ell+h$ to the right. Since
$|s_1(aL\pm r)|=2\sin(\pi r/L)$ for $0<r<L$, we obtain
\begin{equation}
  \prod_{\substack{m-\ell\le j\le m+\ell\\ j\ne aL}}|s_1(j)|
 =S_{\ell-h}S_{\ell+h}.
\end{equation}
The product on the right is nonzero precisely for
$|h|\le\ell<L-|h|$. To compare its sum over $\ell$ with the
sum at $h=0$, define
\[
 T=\sum_{j\in\Z}S_j^2,\qquad
 G(h)=\frac{1}{T}\sum_{j\in\Z}S_{j-h}S_{j+h}.
\]
Thus $\sum_\ell S_{\ell-h}S_{\ell+h}=T G(h)$, with $T$ giving
the overall scale and $G(h)$ the relative overlap. By symmetry and
Cauchy--Schwarz,
$G(-h)=G(h)$ and $0\le G(h)\le G(0)=1$.

\begin{figure}[t]
\centering
\begin{tikzpicture}[font=\footnotesize,line join=round,line cap=round,
                     ax/.style={draw=black!57,line width=.42pt}]
\begin{scope}[x=.155cm,y=2.02cm,shift={(-130,0)}]
  \node[anchor=west,font=\small\bfseries] at (130,1.52) {Overlapping products};
  \draw[inkblue,thick] (130.3,1.245)--(134,1.245) node[right,text=black] {$S_{j+5}$};
  \draw[inkrust,dashed,thick] (151,1.245)--(155,1.245) node[right,text=black] {$S_{j-5}$};
  \draw[ax] (130,1.05)--(130,0)--(170,0);
  \foreach \j in {130,140,150,160,170}{
    \draw[ax] (\j,0)--++(0,-.04) node[below,text=black] {$\j$};}
  \foreach \y in {0,1}{
    \node[left] at (130,\y) {$\y$};}
  \draw[black!35,densely dotted] (130,1)--(170,1);
  \path[fill=inkblue!17] (130,0)--plot coordinates {(130,0.000075) (131,0.000169) (132,0.000369) (133,0.000779) (134,0.001588) (135,0.003128) (136,0.005943) (137,0.010876) (138,0.019147) (139,0.032383) (140,0.052536) (141,0.081630) (142,0.121284) (143,0.172022) (144,0.232502) (145,0.298899) (146,0.364776) (147,0.421733) (148,0.460901) (149,0.475038) (150,0.460604) (151,0.419047) (152,0.356705) (153,0.283240) (154,0.209114) (155,0.143042) (156,0.090310) (157,0.052407) (158,0.027825) (159,0.013448) (160,0.005884) (161,0.002316) (162,0.000814) (163,0.000254) (164,0.000069) (165,0.000016) (166,0.000003) (167,0.000001) (168,0.000000) (169,0.000000)}--(169,0)--cycle;
  \draw[inkblue,line width=1.05pt] plot coordinates {(130,0.069871) (131,0.097073) (132,0.132407) (133,0.177196) (134,0.232502) (135,0.298899) (136,0.376206) (137,0.463231) (138,0.557559) (139,0.655450) (140,0.751901) (141,0.840915) (142,0.915990) (143,0.970802) (144,1.000000) (145,1.000000) (146,0.969619) (147,0.910417) (148,0.826642) (149,0.724752) (150,0.612587) (151,0.498323) (152,0.389420) (153,0.291759) (154,0.209114) (155,0.143042) (156,0.093140) (157,0.057564) (158,0.033660) (159,0.018556) (160,0.009605) (161,0.004647) (162,0.002091) (163,0.000869) (164,0.000332) (165,0.000115) (166,0.000036) (167,0.000010) (168,0.000002) (169,0.000001)};
  \draw[inkrust,dashed,line width=1.05pt] plot coordinates {(130,0.001079) (131,0.001746) (132,0.002788) (133,0.004395) (134,0.006831) (135,0.010465) (136,0.015796) (137,0.023478) (138,0.034341) (139,0.049406) (140,0.069871) (141,0.097073) (142,0.132407) (143,0.177196) (144,0.232502) (145,0.298899) (146,0.376206) (147,0.463231) (148,0.557559) (149,0.655450) (150,0.751901) (151,0.840915) (152,0.915990) (153,0.970802) (154,1.000000) (155,1.000000) (156,0.969619) (157,0.910417) (158,0.826642) (159,0.724752) (160,0.612587) (161,0.498323) (162,0.389420) (163,0.291759) (164,0.209114) (165,0.143042) (166,0.093140) (167,0.057564) (168,0.033660) (169,0.018556)};
  \node[below] at (150,-.22) {product index $j$};
\end{scope}
\begin{scope}[x=.212cm,y=2.02cm,shift={(25.2,0)}]
  \node[anchor=west,font=\small\bfseries] at (13,1.52) {Decay with offset};
  \fill[inkrust] (14,1.25) circle(1.7pt) node[right,text=black] {$G(h)$};
  \draw[inkblue,thick] (25,1.245)--(28,1.245)
     node[right,text=black] {$e^{-\kappa h^2/L}$};
  \draw[ax] (13,1.05)--(13,0)--(43,0);
  \foreach \j in {-15,-10,-5,0,5,10,15}{
    \draw[ax] ({28+\j},0)--++(0,-.04) node[below,text=black] {$\j$};}
  \foreach \y in {0,1}{
    \node[left] at (13,\y) {$\y$};}
  \draw[black!35,densely dotted] (13,1)--(43,1);
  \begin{scope}[xshift=5.936cm]
    \draw[inkblue,line width=.85pt,domain=-15:15,samples=91]
          plot (\x,{exp(-pi*sqrt(3)*\x*\x/180)});
    \draw[inkrust] plot[only marks,mark=*,mark size=1.38pt] coordinates {(-15,0.001435) (-14,0.003231) (-13,0.006935) (-12,0.014170) (-11,0.027512) (-10,0.050690) (-9,0.088504) (-8,0.146249) (-7,0.228460) (-6,0.337024) (-5,0.469073) (-4,0.615461) (-3,0.760768) (-2,0.885458) (-1,0.970027) (0,1.000000) (1,0.970027) (2,0.885458) (3,0.760768) (4,0.615461) (5,0.469073) (6,0.337024) (7,0.228460) (8,0.146249) (9,0.088504) (10,0.050690) (11,0.027512) (12,0.014170) (13,0.006935) (14,0.003231) (15,0.001435)};
  \end{scope}
  \node[below] at (28,-.22) {offset $h$};
\end{scope}
\end{tikzpicture}
\caption{At $L=180$ and $h=5$, the left panel shows the two products
divided by $\max_j S_j$ and shades their pointwise product. The right
panel compares $G(h)$ with the Gaussian in Lemma~\ref{sine:corr}.
For $h=5$ the two values are $0.46907$ and $0.46966$, respectively.}
\label{overlap}
\end{figure}
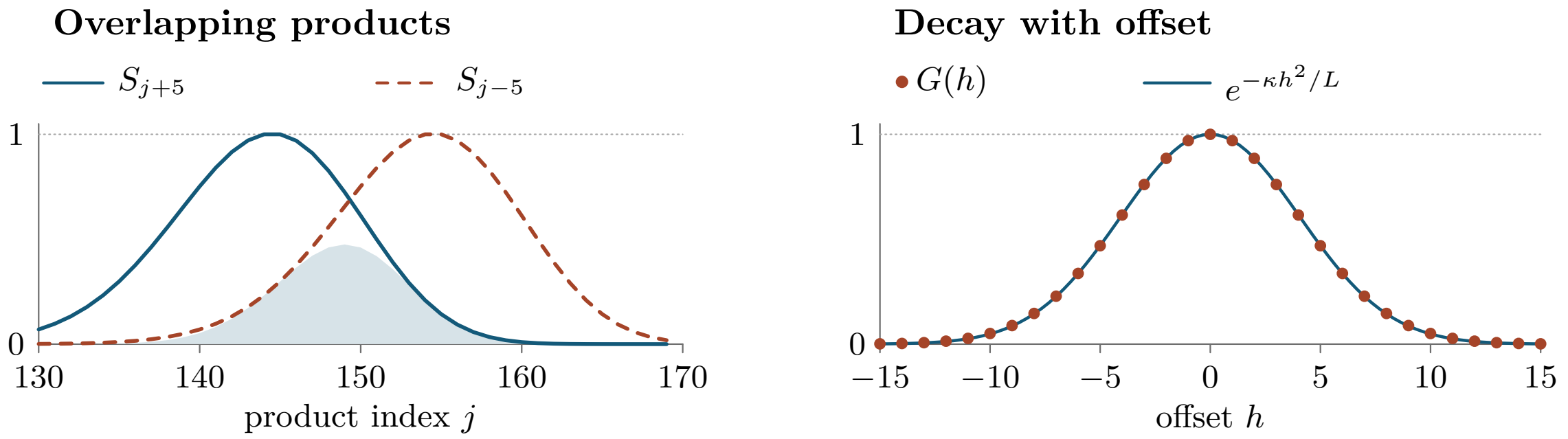

At $m=L$ and $q=\zeta_L$, each factor in \eqref{hab} equals
$4\sin^2(\pi r/L)$. Hence $T=J_L(E;\zeta_L)$, and Andersen and Hansen
\cite[Theorem~1]{Andersen2005} give
\begin{equation}\label{sine:scale}
 T\sim 3^{-1/4}L^{3/2}\exp\left(\frac{LV}{2\pi}\right).
\end{equation}
Reflection gives $S_jS_{L-1-j}=S_{L-1}=L$ for $0\le j<L$
\cite[Sec.~2]{Hang}. The ratio $S_j/S_{j-1}=2\sin(\pi j/L)$
exceeds one precisely for $L/6<j<5L/6$. Since $S_{L-1}>S_0$,
a maximum occurs at $j_0=\lfloor 5L/6\rfloor$. Put
\[
 g(u)=\log(2\sin\pi u),\qquad \xi=5/6,\qquad
 \kappa=-g'(\xi)=\pi\sqrt3.
\]
The peak has width of order $\sqrt L$. 
Since $S_j$ attains its maximum at $j=j_0$, the shifted products
$S_{j-h}$ and $S_{j+h}$, regarded as functions of $j$ for fixed
$h$, attain their maxima when $j-h=j_0$ and $j+h=j_0$,
respectively. Thus their peaks are separated by $2|h|$.
As $|h|$ increases, the overlap of the two products decreases,
as illustrated in Figure~\ref{overlap}.

L\^e and Tran \cite[Sec.~4.1.1]{LT} obtained the Gaussian approximation
for $S_{j-h}S_{j+h}$ near $(h,j)=(0,5L/6)$. The same product appears
in Hang's derivative estimate \cite[Eq.~(6)]{Hang}. We need two
kinds of control on $G(h)$. A Gaussian bound lets us discard colors
far from a multiple of $L$. For the remaining colors we need a
more precise approximation. In particular, at fixed $h$ an error
of order $1/L$ could obscure the very coefficient we use in
Section~\ref{sec:cancel} for odd $b\ge3$.

Throughout, $L\to\infty$ and the estimates are uniform in the indicated
ranges. Implied constants may depend on fixed parameters and, when
$L(1-x)\to\rho\ne0$, on eventual upper and positive lower bounds for
$L|1-x|$. We write $\asymp$ for two-sided bounds by constant multiples.

We take $H=L^{3/5}$. Since $H^2/L=L^{1/5}$, the bound below makes
$G(h)$ smaller than every inverse power of $L$ for $|h|>H$.

\begin{lemma}[Overlap of the two products]\label{sine:corr}
For some $c_0>0$ and every integer $h$,
$G(h)\ll\exp(-c_0h^2/L)$. Uniformly for $|h|\le H$, with $t=h^2/L$,
\begin{equation}\label{sine:gaussian}
 G(h)=e^{-\kappa t}
 +O\big(L^{-1}(t+t^2)e^{-c_0t}\big)+O(e^{-c_0L}).
\end{equation}
The error is $O(L^{-1})$ uniformly. For each fixed $h$,
\[
 G(h)=1-\frac{\kappa h^2}{L}+O_h(L^{-2}).
\]
\end{lemma}

\begin{proof}
We first estimate $S_j$ near its maximum. Since $g(\xi)=0$ and
$g'(\xi)=-\kappa$, we have $g(\xi+y)=-\kappa y+O(y^2)$. For
$0\le r\le\delta L$, using $j_0=L\xi+O(1)$ gives
\[
 \log\frac{S_{j_0+r}}{S_{j_0}}
 =\sum_{k=1}^r g\left(\frac{j_0+k}{L}\right)
 =-\frac{\kappa r^2}{2L}
 +O\left(\frac rL+\frac{r^3}{L^2}\right).
\]
Reversing the sum gives the same estimate for $-\delta L\le r<0$
with $|r|$ in the error. Since $|r|^3/L^2\le\delta r^2/L$, choosing
$\delta$ small keeps the quadratic coefficient strictly negative.
Also $r^2/L=(j-L\xi)^2/L+O(1)$ for $j=j_0+r$. Exponentiating gives
\begin{equation}\label{sine:envelope}
 C^{-1}e^{-C(j-L\xi)^2/L}\le S_j/S_{j_0}
 \le Ce^{-c_0(j-L\xi)^2/L}
\end{equation}
for $j/L$ in a fixed neighborhood of $\xi$.

Outside this neighborhood monotonicity bounds $S_j$ by the maximum
of $1$ and the two boundary values. All three are exponentially small
relative to $S_{j_0}$ by $S_{j_0}^2\ge T/L$, \eqref{sine:scale} and
\eqref{sine:envelope}. Thus the upper bound holds globally after
decreasing $c_0$. Squaring and summing gives
$T/S_{j_0}^2\ll\sum_j e^{-2c_0(j-L\xi)^2/L}\ll\sqrt L$.
The reverse bound follows from $S_j\gg S_{j_0}$ for the
$\asymp\sqrt L$ indices with $|j-L\xi|\le\sqrt L$. Thus
$T\asymp\sqrt L\,S_{j_0}^2$. Multiplying the two shifted bounds
and using $(v-h)^2+(v+h)^2=2v^2+2h^2$ with $v=j-L\xi$ gives
\[
 \frac{S_{j-h}S_{j+h}}{T}
 \ll L^{-1/2}e^{-c_0(j-L\xi)^2/L}e^{-c_0h^2/L}.
\]
Summing over $j$ proves the global bound for $G(h)$.

For the sharper estimate, assign probability $S_j^2/T$ to
$j=0,\ldots,L-1$ and write $X=j/L-\xi$. Then
\[
 G(h)=\mathbb E\left[\frac{S_{j-h}S_{j+h}}{S_j^2}\right],
 \qquad
 \mathbb E X^2\ll L^{-5/2}\sum_j(j-L\xi)^2e^{-c_0(j-L\xi)^2/L}
 \ll L^{-1},
\]
where the second estimate uses the Gaussian bound at $h=0$.
The second moment alone gives only $\mathbb E|X|=O(L^{-1/2})$.
When we average the linear term in the Taylor expansion below,
we need the stronger bound $\mathbb E X=O(L^{-1})$ for the
signed displacement. To obtain it, we use the recurrence for
$S_j^2$. Put $f(u)=4\sin^2(\pi u)-1$. Since
$S_{j+1}^2-S_j^2=S_j^2 f((j+1)/L)$, telescoping gives
\[
 \mathbb E f((j+1)/L)
 =\frac1T\sum_{j=0}^{L-1}(S_{j+1}^2-S_j^2)
 =\frac{S_L^2-S_0^2}{T}=-\frac1T.
\]
Expanding $f$ at $\xi$ with increment $X+1/L$ gives
$-1/T=-2\kappa(\mathbb E X+1/L)+O(L^{-1})$, since $f(\xi)=0$,
$f'(\xi)=-2\kappa$ and $\mathbb E(X+1/L)^2=O(L^{-1})$.
This proves the required first moment bound.

By evenness take $0\le h\le H$. The shifted bound above allows us
to restrict to $j/L$ near $\xi$ at exponentially small cost.
In the logarithm of the ratio, pair the arguments $(j+r)/L$ and
$(j-r+1)/L$ about their midpoint $u_j=(j+1/2)/L$. The quadratic
terms then cancel in the Taylor expansion
\begin{align*}
 \log\frac{S_{j-h}S_{j+h}}{S_j^2}
 &=\sum_{r=1}^h\left[g\left(u_j+\frac{r-1/2}{L}\right)
                    -g\left(u_j-\frac{r-1/2}{L}\right)\right]\\
 &=t g'(u_j)+O(t^2/L).
\end{align*}
Indeed $2\sum_{r=1}^h(r-1/2)=h^2$ and the cubic errors sum to
$O(h^4/L^3)$. Since $H/L\to0$, all arguments lie in a slightly larger
neighborhood where $g'\le-c_0$. By the mean value theorem each
difference is at most $-2c_0(r-1/2)/L$. Thus both the logarithm
and $t g'(u_j)$ are at most $-c_0t$, so their exponentials differ
by $O(t^2e^{-c_0t}/L)$.

Finally, put $\Phi_t(u)=e^{t g'(u)}$. Differentiation gives
$|\Phi_t'|\ll t e^{-c_0t}$ and $|\Phi_t''|\ll(t+t^2)e^{-c_0t}$.
Taylor expansion at $\xi$ gives
\[
 \Phi_t(u_j)=e^{-\kappa t}+\Phi_t'(\xi)(u_j-\xi)
 +O\big((t+t^2)e^{-c_0t}(u_j-\xi)^2\big).
\]
Since $u_j-\xi=X+1/(2L)$, the two moment bounds show that the
linear term and remainder together contribute
$O((t+t^2)e^{-c_0t}/L)$ on averaging. Restoring the exponentially
small tails proves \eqref{sine:gaussian}. Since $(t+t^2)e^{-c_0t}$
is bounded, the error is uniformly $O(L^{-1})$. For fixed $h$ it is
$O_h(L^{-2})$, and the result follows by expanding $e^{-\kappa t}$.
\end{proof}

\subsection{The displaced products}\label{sec:displaced}

As above, we use $x=x_N$ with $L(1-x)\to\rho\ne0$.
For $0\le j<L$ define $S_j(x)=\prod_{r=1}^j s_x(r)$, so that $S_j(1)=S_j$, and put
\begin{equation}\label{sine:Z}
 P_L(x)=\left(\frac{S_{j_0}(x)}{S_{j_0}}\right)^2,
 \qquad Z=(1-x)T P_L(x).
\end{equation}
The factor $P_L(x)$ measures the change in the two products near
their maximum. We retain it to resolve terms of order $1/L$ in the
cable sum, and keep $1-x$ since no rate of convergence of $L(1-x)$
to $\rho$ is assumed.

For $m>0$ let $k_\ell$ count the multiples of $L$ in
$[m-\ell,m+\ell]$. We shall see that it suffices to retain intervals
containing exactly one multiple. If $k_\ell$ is odd and at least
three, the product contains at least three small sine factors.
If $k_\ell$ is even, including zero, the terms alternate in sign
within each block of consecutive indices considered below.
We exploit this cancellation by summation by parts.

\begin{lemma}[Reduction to intervals containing one multiple]\label{sine:reduction}
Fix $C'>0$ and write $m=aL+h$, $|h|\le L/2$. Then
$P_L(x)=1+O(L^{-1}\log L)$ and, uniformly for $1\le m\le C'L$,
\[
 Y_m(x)=\sum_{\substack{0\le\ell<m\\ k_\ell=1}} U_\ell
           +O(TL^{-3}).
\]
If $|h|>H$, then $Y_m(x)=O_M(TL^{-M})$ for every fixed $M>0$.
\end{lemma}

\begin{proof}
We may assume $C'\ge1$. For $1\le j\le 2C'L$ with $L\nmid j$,
$|s_x(j)-s_1(j)|\ll |1-x|/L$ by the mean value theorem, while
$|s_1(j)|\gg\operatorname{dist}(j,L\Z)/L$. Summing relative errors over
the bounded number of periods costs $O(|1-x|\log L)$ by the harmonic
sum. Thus products over nonmultiples change by a factor
$1+O(|1-x|\log L)$, proving the estimate for $P_L(x)$ and
$|Z|\asymp T/L$.

For the interval in \eqref{interval} write
\[
 m+\ell=A_+L+u_+,\qquad m-\ell-1=A_-L+v,\qquad
 u_-=L-1-v,\qquad 0\le u_+,v<L.
\]
Thus $k=k_\ell=A_+-A_-$. At $x=1$ the product of absolute values over
the nonmultiples is
\[
 \frac{L^{A_+}S_{u_+}}{L^{A_-}S_v}=L^{k-1}S_{u_+}S_{u_-},
\]
since each complete period with its zero omitted contributes $L$
and $S_vS_{u_-}=L$. At the displaced phase each multiple contributes
$O(|1-x|/L)$. Restoring the prefactor in \eqref{interval} gives
\begin{equation}\label{sine:block}
 |U_\ell|\ll |1-x|^k S_{u_+}S_{u_-},\qquad
 \sum_{\ell=0}^{m-1}S_{u_+}S_{u_-}\ll T.
\end{equation}
The second estimate follows by Cauchy--Schwarz, since each residue
occurs at most $\lceil C'\rceil+1$ times as either $u_+$ or $u_-$.

For $k=0$ and $k=2$ these absolute bounds give only $O(T)$ and
$O(TL^{-2})$, respectively. To exploit cancellation, split the
range of $\ell$ into the bounded number of blocks with fixed
$A_-,A_+$. On a block with even $k$ we have
\[
 U_{\ell+1}=\nu_\ell U_\ell,\qquad
 \nu_\ell=-s_x(m-\ell-1)s_x(m+\ell+1).
\]
When $\ell$ and $\ell+1$ belong to the same block, the two new
factors are nonmultiples in periods of the same parity. Their
signs agree for large $L$, so $\nu_\ell\le0$.

Within any fixed number of steps of a block endpoint, $U_\ell/T$
is exponentially small. Indeed either $u_+$ or $u_-$ is within
bounded distance of $0$ or $L$, or $\ell=O(1)$ and
$u_++u_-=2\ell+(1-k)L\le L+O(1)$. In each case at least one product
is exponentially below its maximum by \eqref{sine:envelope}.

In a weighted sum $\sum_\ell\eta_\ell U_\ell$ over the block, insert
$U_\ell=(U_\ell-U_{\ell+1})/(1-\nu_\ell)$ and shift the second index.
Apart from exponentially small boundary terms, this replaces
$\eta_\ell$ by
\[
 \frac{\eta_\ell}{1-\nu_\ell}-\frac{\eta_{\ell-1}}{1-\nu_{\ell-1}}.
\]
As a function of $\ell/L$, $(1-\nu_\ell)^{-1}$ has bounded derivatives
of every fixed order, since the sine arguments have bounded slopes
and $1-\nu_\ell\ge1/2$ even between successive indices for large $L$.
Each difference gains $1/L$ by the mean value theorem, also for each
fixed derivative of the weight. Starting from $\eta_\ell=1$, after
$r$ iterations we obtain $O_r(TL^{-r})$ by \eqref{sine:block}.

For odd $k\ge3$, \eqref{sine:block} bounds the total absolute
contribution by $O(|1-x|^3T)=O(TL^{-3})$. Together with the even
blocks this proves the reduction. Finally, for every odd $k$,
$A_-+A_++1$ is even, whence
\[
 |u_+-u_-|=|2m-(A_-+A_++1)L|
 \ge 2\operatorname{dist}(m,L\Z)=2|h|.
\]
For $|h|>H$ at least one index lies farther than $H$ from $L\xi$,
so \eqref{sine:envelope} gives decay faster than every power
since $H^2/L=L^{1/5}$.
\end{proof}

Since $|Z|\asymp T/L$, the error in Lemma~\ref{sine:reduction} becomes $O(L^{-2})$ after division by $Z$.

\begin{lemma}[Uniform estimate for signed colors]\label{sine:profile}
Fix $C'>0$. For each integer $n$ with $0<|n|\le C'L$, write
$n=aL+h$, $|h|\le L/2$, breaking ties arbitrarily. Uniformly in $n$,
\begin{equation}\label{sine:profileeq}
 \frac{Y_n(x)}{Z}=(-1)^{a+h}aG(h)+O(L^{-7/5}).
\end{equation}
For $|h|>H$, both $Y_n(x)/Z$ and $aG(h)$ are $O_M(L^{-M})$
for every fixed $M>0$.
\end{lemma}

\begin{proof}
If $n=aL+h$, then $-n=(-a)L-h$ is an admissible decomposition
of $-n$.
Since $Y_n$ is odd and $G$ is even, it suffices to treat
$n>0$, so $m=|n|=n$. For $|h|>H$ apply
Lemmas~\ref{sine:corr} and~\ref{sine:reduction}.
Suppose $|h|\le H$. An interval containing exactly one multiple
of $L$ must contain $aL$. For $a=0$ there is no such interval,
and Lemma~\ref{sine:reduction} gives $Y_m(x)/Z=O(L^{-2})$.

For $a\ge1$ the relevant range is $|h|\le\ell<L-|h|$, with
$u_\pm=\ell\pm h$. By \eqref{sine:block} and \eqref{sine:envelope}
we may restrict to $|\ell-L\xi|\le H$ at a cost smaller than every
inverse power of $L$ after normalization. Since $aL=a(N+x)+a(1-x)$,
the factor at $aL$ including the prefactor is
\[
 \frac L{2\pi}s_x(aL)=(-1)^a a(1-x)\big(1+O(|1-x|/L)\big).
\]
Extracting $(-1)^a$ from each of the other $2\ell$ sines leaves
the $\ell-h$ factors on the left negative. Including $(-1)^\ell$
gives the sign $(-1)^{a+\ell-h+\ell}=(-1)^{a+h}$ multiplying $a(1-x)$.

\begin{figure}[t]
\centering
\begin{tikzpicture}[x=0.83cm,y=0.65cm,font=\small,line cap=round]
 \draw[thick] (-4,0) -- (8,0);
 \foreach \j in {-4,...,8} {\fill (\j,0) circle (1.7pt);}
 \foreach \j in {1,...,4} {
  \draw[inkblue,line width=.7pt] (-\j,0.12) to[out=55,in=125,looseness=0.7] (\j,0.12);
 }
 \draw[inkrust,very thick] (5,-.35) -- (5,-.55) -- (8,-.55) -- (8,-.35);
 \node[below,inkrust] at (6.5,-.55) {unpaired};
 \foreach \j in {5,...,8}{\draw[inkrust,fill=inkrust] (\j,0) ++(-1.9pt,-1.9pt) rectangle ++(3.8pt,3.8pt);}
 \fill[white] (0,0) circle (3.3pt);
 \draw[thick] (0,0) circle (3.3pt);
 \node[below] at (-4,-.17) {$m-\ell$};
 \node[below] at (0,-.17) {$aL$};
 \node[below] at (2,-.17) {$m$};
 \node[above] at (8,.14) {$m+\ell$};
\end{tikzpicture}
\caption{An interval with one multiple, $\ell=6$ and $h=2$.
The open circle marks the small factor at $aL$. Four pairs have equal distances from $aL$,
leaving $2|h|$ unpaired factors (squares).}
\label{sine:fig}
\end{figure}
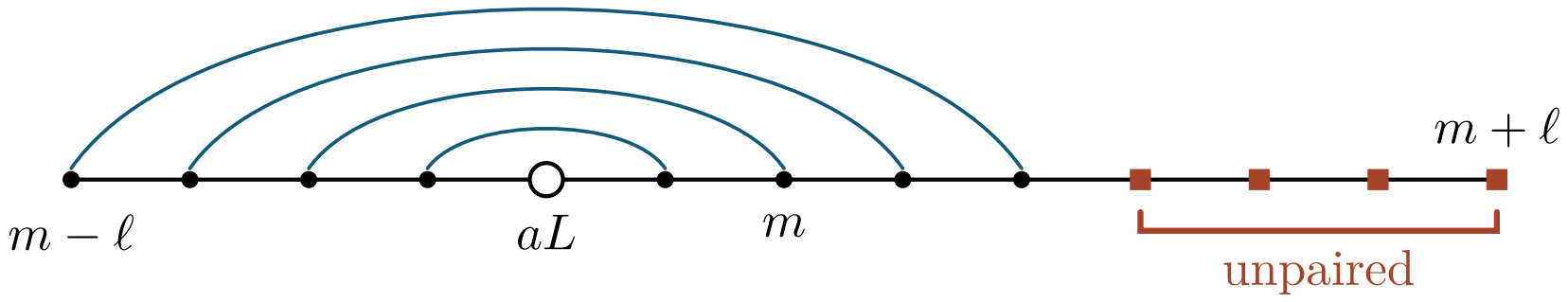

Pair factors at equal distances $r$ from $aL$ as in
Figure~\ref{sine:fig}. The identity
$\sin(u+v)\sin(u-v)=\sin^2u-\sin^2v$ gives
\[
 \frac{|s_x(aL-r)s_x(aL+r)|}{s_x(r)^2}
 =1-\frac{\sin^2(\pi a(1-x)/(N+x))}{\sin^2(\pi r/(N+x))}.
\]
The linear error in $a(1-x)$ cancels. Since
$|\sin(\pi r/(N+x))|\gg r/L$ in this range, the error per pair
is $O((1-x)^2/r^2)$. Summing over $r$ gives a total relative error
$O((1-x)^2)$. The $2|h|$ unpaired factors lie near $\xi L$,
so replacing $r\pm a(1-x)$ by $r$ costs $O(|h|\,|1-x|/L)$ in total
relative error.

Finally, in comparing $S_{\ell\pm h}(x)/S_{\ell\pm h}$ with
$S_{j_0}(x)/S_{j_0}$, all but $O(H)$ factors cancel. The remaining
indices lie near $\xi L$, so each ratio differs from one by
$O(|1-x|/L)$. The two products thus supply the common factor $P_L(x)$,
and we obtain
\[
 U_\ell=(-1)^{a+h}a(1-x)P_L(x)S_{\ell-h}S_{\ell+h}
 \left(1+O\left((1-x)^2+\frac{H|1-x|}{L}\right)\right).
\]
The sum of $S_{\ell-h}S_{\ell+h}$ over $|h|\le\ell<L-|h|$ is
$TG(h)$, with negligible tails outside the retained range.
Summing and dividing by $Z$ gives \eqref{sine:profileeq}, since
$G(h)\le1$, $|1-x|\asymp L^{-1}$ and $H/L^2=L^{-7/5}$.
\end{proof}

Consider again $m=N=L-1$. At $x=1$ every term with $\ell>0$
in \eqref{interval} vanishes because it contains $s_1(L)=0$. Thus
$J_N(E;\zeta_L)=1$. At the shifted phase we have $a=1$, $h=-1$
and $B_N(x)\to1$. Lemmas~\ref{sine:corr} and~\ref{sine:profile}
now give
\[
 J_N(E;q_N(x))\sim Z\sim\rho T/L.
\]
Thus the small factor costs a power of $L$, while $T$ supplies
the full exponential growth. By \eqref{sine:scale} and
multiplicativity, the uncabled connected sum has rate $bV$ for
every $\rho\ne0$. For a cable, we still have to show that
summing over the different colors preserves this rate.

\section{The normalized cabling sum}\label{sec:colors}

Assume $L(1-x)\to\rho\ne0$. By \eqref{sine:scale}, \eqref{sine:Z}
and Lemma~\ref{sine:reduction}, $\log|Z|=LV/(2\pi)+O(\log L)$.
It therefore suffices to bound the absolute value of the cabling
sum \eqref{Ysum} divided by $Z^b$ above and below by powers of $L$.
Only the lower bound is sensitive to cancellation.

\subsection{When a single color dominates}

For each $n\in\NN$, write $n=aL+h$ with $|h|\le L/2$, breaking ties
arbitrarily. Then $|a|\le w$. Since $n=a(N+x)+h+a(1-x)$,
\begin{equation}\label{nearB}
 B_n=(-1)^a\frac L\pi\sin\left(\frac{\pi\big(h+a(1-x)\big)}{N+x}\right).
\end{equation}
For $h\ne0$ this gives $|B_n|\asymp |h|$, whereas
$B_{aL}\sim(-1)^a a(1-x)$ for $a\ne0$. Thus all denominators in
\eqref{Ysum} are nonzero for large $L$. At $h=0$ the factor
$B_n^{-D}$ has size $L^{b-1}$, which explains why a single color
can dominate when $b\ge2$. By Lemma~\ref{sine:profile}, the $O(L)$
terms with $|h|>H=L^{3/5}$ together contribute $O_M(L^{-M})$ after
normalization, for every fixed $M>0$.

To determine which offsets occur, recall from \eqref{colors} that
$n\equiv c=1+w(L-2)\pmod{2w}$. Put $r_a=c-aL$. For $|h|\le H$
and large $L$, we have $aL+h\in\NN$ exactly when $h\in\mathcal H_a$,
where
\begin{equation}\label{sets}
 \mathcal H_a=
 \begin{cases}
 r_a+2w\Z,& |a|<w,\\
 \{1-2wj:j\ge1\},& a=w,\\
 \{1+2wj:j\ge1\},& a=-w.
 \end{cases}
\end{equation}
Indeed, for $|a|<w$ the entire interval $[aL-H,aL+H]$ lies between
the extreme colors $-wL+1+2w$ and $wL+1-2w$. At $a=\pm w$ only
one side of each progression remains. Together the two ends give
$\mathcal H_{-w}\cup\mathcal H_w=(1+2w\Z)\setminus\{1\}$.
The missing offset $h=1$ at $a=-w$ is precisely the omitted color
$n_0=1-wL$ of Section~\ref{sec:finite}.

\begin{figure}[t]
\centering
\begin{tikzpicture}[x=2.68cm,y=1cm,font=\small]
\foreach \x in {-2,-1,0,1,2}{
 \draw[densely dashed,black!45] (\x,.1)--(\x,.52) (\x,1.26)--(\x,1.66);
 \node[above] at (\x,1.66) {$\x$};}
\node[above] at (2.34,1.66) {$n/L$};
\foreach \L/\y in {9/1.26,10/.10}{
 \node[left] at (-2.05,\y) {$L=\L$};
 \draw (-2,\y)--(2,\y);
 \pgfmathtruncatemacro{\stop}{\L-2}
 \foreach \j in {0,...,\stop}{
  \pgfmathtruncatemacro{\n}{1-2*(\L-2)+4*\j}
  \fill ({\n/\L},\y) circle (1.8pt);
  \node[below] at ({\n/\L},\y-.065) {$\n$};}}
\draw[very thick,inkrust] (-1,1.26) circle (4.1pt);
\draw[thick,inkrust,fill=white] ({-19/10},.10) circle (2.6pt);
\node[below,inkrust] at ({-19/10},.035) {$-19$};
\end{tikzpicture}
\caption{For $w=2$ the filled dots are companion colors $n$, plotted
at $n/L$. When $N=8$ ($L=9$), the circled color $-9$ is a multiple
of $L$. When $N=9$ ($L=10$), all companion colors are odd and
no multiple occurs. The open circle marks the omitted color
$n_0=-19=-2L+1$, which has offset $h=1$ from $-2L$.}\label{samples}
\end{figure}
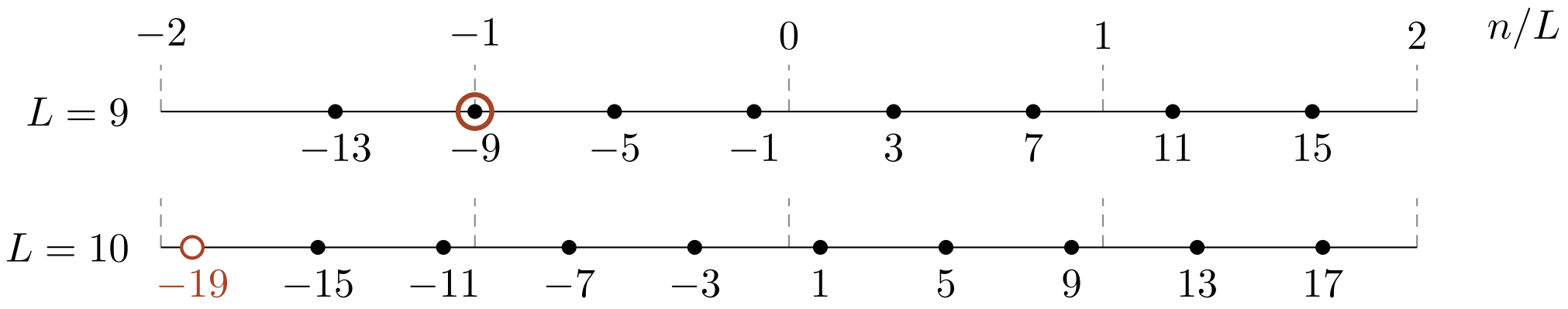

As in Hang's argument at the usual root \cite[Sec.~3]{Hang}, the
existence of a multiple reduces to a congruence. Setting $h=0$
in \eqref{sets} gives
\[
 aL\in\NN\quad\Longleftrightarrow\quad
 |a|<w\quad\text{and}\quad(a+w)L\equiv1\pmod{2w}.
\]
Thus $a+w$ must represent the inverse of $L$ modulo $2w$.
The range $1\le a+w\le 2w-1$ contains exactly one such integer
if $\gcd(L,2w)=1$ and none otherwise (Figure~\ref{samples}).

\begin{proposition}[One dominant color]\label{multiple}
If $b\ge2$ and $\gcd(L,2w)=1$, the unique multiple $aL\in\NN$ gives
\[
 |J_N(K;q_N(x))|\sim |a|\,|1-x|^{-D}|Z|^b.
\]
\end{proposition}
\begin{proof}
Divide \eqref{Ysum} by $Z^b$. Since $G(0)=1$ and $|W_n(x)|=1$,
Lemma~\ref{sine:profile} and \eqref{nearB} give the magnitude of the
term with $h=0$ as
\[
 \frac{|Y_{aL}/Z|^b}{|B_{aL}|^D}
 \sim\frac{|a|^b}{|a(1-x)|^D}
 =|a|\,|1-x|^{-D}\asymp L^D.
\]
For $h\ne0$ each term is $O(|h|^{-D})$, and there are at most
$2w+1$ choices of $a$ per offset. The sum of their absolute values
is $O(\sum_{h=1}^L h^{-D})=O(\log L)=o(L^D)$. The reverse triangle
inequality and $B_N\to1$ prove the claim.
\end{proof}

\subsection{Relative phases and the case \texorpdfstring{$b=1$}{b=1}}

For $b=1$ the denominator $B_n^D$ disappears, so even a color with
$h=0$ has no advantage over its neighbors. We compute the relative
phases for all $b$, as we shall need them again in Section~\ref{sec:cancel}.

Put $\mu=\pi i p/(2w)$ and $\omega_L=e^{-\mu(1+w^2(N^2-1))/L}$.
Since $n^2/L=2an-a^2L+h^2/L$ and $2\mu a(n-c)\in2\pi i\Z$,
the weight \eqref{weights} factors as
\begin{equation}\label{W}
 W_n(1)=\omega_L\exp\big(\mu(2ac-a^2L)\big)\exp(\mu h^2/L).
\end{equation}
Since $1/(N+x)-1/L=(1-x)/(L(N+x))=O(L^{-3})$ and $n=O(L)$,
we have $W_n(x)/W_n(1)=1+O(L^{-1})$ uniformly.

For $h\ne0$, combining \eqref{sine:profileeq} and \eqref{nearB}
in \eqref{Ysum} gives the sign $(-1)^{b(a+h)-aD}=(-1)^{a+b r_a}$
in addition to the factor $a^b/h^D$, since $D=b-1$ and
$h\equiv r_a\pmod{2w}$. For $b=1$ the same sign applies at $h=0$.
We absorb this sign into the phase. A common phase has no effect
on the absolute value of the sum. We choose $a=w$ as the reference
because the factors $\beta_w$ and $\beta_{-w}$ defined below
coincide. Set
\begin{equation}\label{phases}
 \beta_a=(-1)^{a+b r_a}e^{\mu(2ac-a^2L)},\qquad
 \gamma_a=\frac{\beta_a}{\beta_w},\qquad
 F_L=\frac{B_N J_N(K;q_N(x))}{\omega_L\beta_w Z^b}.
\end{equation}
Fixing $L$ modulo $2w$ fixes the sets of offsets $\mathcal H_a$
in \eqref{sets}. Fixing $L$ modulo $4w$ also fixes the roots of
unity $\gamma_a$. At the two ends the signs in $\beta_a$ agree
and $e^{4\mu wc}=1$, so $\gamma_{-w}=\gamma_w=1$. The factors
$(-w)^b$ and $w^b$ still have opposite signs when $b$ is odd.
Since $B_N\to1$ and $|\omega_L\beta_w|=1$, our goal on each
class modulo $4w$ is
\begin{equation}\label{goal}
 L^{-A}\ll |F_L|\ll L^A\qquad\text{for some fixed }A>0.
\end{equation}
Proposition~\ref{multiple} proves this when $b\ge2$ and $\gcd(L,2w)=1$.

For $b=1$ the two ends carry opposite weights $w$ and $-w$.
The difference between their absolute offsets $2wj-1$ and $2wj+1$
leaves a constant term. We also use the next lemma for $b=3$.

\begin{lemma}[Sums over full and half progressions]\label{trap}
Let $\psi$ be an even $C^2$ function on $\R$ with $\psi,\psi',\psi''$
integrable. For fixed $r$,
\begin{align}
 \sum_{h\in r+2w\Z}\psi(h/\sqrt L)
   &=\frac{\sqrt L}{2w}\int_{\R}\psi(u)\,du+O(L^{-1/2}),\label{whole}\\
 \sum_{j\ge1}\left[\psi\left(\frac{2wj-1}{\sqrt L}\right)
                 -\psi\left(\frac{2wj+1}{\sqrt L}\right)\right]
   &=\frac{\psi(0)}{w}+O(L^{-1/2}).\label{half}
\end{align}
\end{lemma}
\begin{proof}
Put $\delta=2w/\sqrt L$. For fixed $t$, Euler--Maclaurin summation
\cite[\href{https://dlmf.nist.gov/2.10.E1}{Eq.~(2.10.1)}]{NIST2026} gives
\[
 A(t):=\sum_{j\ge0}\psi((j+t)\delta)
 =\frac1\delta\int_0^\infty\psi(u)\,du
 +\left(\frac12-t\right)\psi(0)+O(\delta).
\]
The remainder on $[t\delta,\infty)$ is $O(\delta\|\psi''\|_1)$,
and moving the lower limit to zero contributes $-t\psi(0)+O(\delta)$.
By evenness the sum in \eqref{whole} is $A(r/(2w))+A(1-r/(2w))$,
so the constant terms cancel. In \eqref{half} the difference
$A(1-1/(2w))-A(1+1/(2w))$ cancels the integrals and leaves
$\psi(0)/w$.
\end{proof}

Combine the Gaussian in \eqref{sine:gaussian} with the quadratic phase in \eqref{W} by writing
\begin{equation}\label{gauss}
 z=b\sqrt3-\frac{ip}{2w},\qquad \phi(u)=e^{-\pi z u^2},\qquad
 \phi(h/\sqrt L)=e^{-b\kappa h^2/L}e^{\mu h^2/L}.
\end{equation}

\begin{proposition}[One figure-eight summand]\label{one}
For $b=1$ and each fixed class of $L$ modulo $4w$,
\begin{equation}\label{oneform}
 F_L=\frac{\sqrt L}{2w}\left(\int_{\R}\phi(u)\,du\right)
      \intr a\gamma_a+1+o(1).
\end{equation}
Consequently \eqref{goal} holds.
\end{proposition}
\begin{proof}
For $|h|\le H$, \eqref{sine:gaussian}, \eqref{sine:profileeq} and
\eqref{W} give the normalized summand $a\gamma_a\phi(h/\sqrt L)+O(L^{-1})$.
The errors sum to $O(H/L)=o(1)$. Since $\Re z>0$, extending each
Gaussian sum beyond $H$ costs $o(1)$. For $|a|<w$, \eqref{whole}
with a fixed representative of $r_a$ modulo $2w$ gives the term of
order $\sqrt L$ in \eqref{oneform}. Since $\phi$ is even and
$\gamma_w=\gamma_{-w}=1$, the two ends contribute
\[
 w\sum_{j\ge1}\left[\phi\left(\frac{2wj-1}{\sqrt L}\right)
                  -\phi\left(\frac{2wj+1}{\sqrt L}\right)\right]
 =\phi(0)+O(L^{-1/2})=1+O(L^{-1/2})
\]
by \eqref{half}. If the coefficient
of $\sqrt L$ vanishes then $F_L\to1$. Otherwise $|F_L|\asymp\sqrt L$.
\end{proof}

\section{Cancellation when every multiple is missed}\label{sec:cancel}

It remains to prove \eqref{goal} when $b\ge2$ and no companion
color is a multiple of $L$. Throughout this section fix a class
of $L$ modulo $4w$ with $\gcd(L,2w)>1$, and assume
$L(1-x)\to\rho\ne0$. Then the sets $\mathcal H_a$ and the
relative phases $\gamma_a$ are fixed, and every offset is nonzero.

Our first approximation to the exact normalized sum $F_L$ keeps
the Gaussian and the relative phases, but replaces $B_n$ by
$(-1)^a h$. With $D=b-1$, this gives
\begin{equation}\label{IL}
 I_L=\sum_{a=-w}^{w}a^b\gamma_a
          \sum_{h\in\mathcal H_a}\frac{\phi(h/\sqrt L)}{h^D}.
\end{equation}
The interior sums run over complete progressions. The two ends
together give $(1+2w\Z)\setminus\{1\}$, with weights $w^b$ and
$(-w)^b$. For even $b$ these weights agree. Completing the
progression and removing $h=1$ then leaves a term $-w^b$ in
the limit. We shall show that the complete progressions cannot
cancel it. For odd $b$ the weights have opposite signs, and we
must examine the first correction to this approximation.

\subsection{The missing offset for even \texorpdfstring{$b$}{b}}

We first sum over a full progression. For integers $s\ge1$
and $r\not\equiv0\pmod{2w}$ put
\begin{equation}\label{Qs}
 Q_s(r)=\lim_{M\to\infty}
       \sum_{\substack{h\equiv r\bmod 2w\\ |h|\le M}}h^{-s}.
\end{equation}
The symmetric cutoff matters only for $s=1$, which occurs when $b=2$.

\begin{lemma}[Sums on complete progressions]\label{cot}
We have $Q_s(r)\in\pi^s\overline{\mathbb Q}$, where
$\overline{\mathbb Q}$ denotes the algebraic numbers, and
\begin{equation}\label{weightedQ}
 \lim_{L\to\infty}\sum_{h\equiv r\bmod 2w}h^{-s}\phi(h/\sqrt L)=Q_s(r).
\end{equation}
\end{lemma}
\begin{proof}
Take $0<r<2w$ and write $h=r+2wk$. Replacing $|h|\le M$ by
$|k|\le M/(2w)$ changes the sum by $O(M^{-s})$. The partial
fraction expansion of the cotangent
\cite[\href{https://dlmf.nist.gov/4.22.E3}{Eq.~(4.22.3)}]{NIST2026}
and its derivatives therefore give
\begin{equation}\label{cotder}
 Q_s(r)=\frac{(-1)^{s-1}}{(s-1)!}
 \left(\frac{\pi}{2w}\right)^s
 \cot^{(s-1)}\left(\frac{\pi r}{2w}\right).
\end{equation}
The cotangent at this angle is algebraic since $e^{\pi i r/w}$ is
a root of unity. Its derivatives are algebraic by $\cot'=-1-\cot^2$.

For $s>1$, \eqref{weightedQ} follows by dominated convergence.
For $s=1$ put $f_L(u)=\phi(u/\sqrt L)/u$. Pairing the indices
$k$ and $-k$ and using the oddness of $f_L$ gives
\[
 f_L(r)+\sum_{k\ge1}\big(f_L(2wk+r)-f_L(2wk-r)\big).
\]
Since $|\phi(t)|+|t\phi'(t)|$ is bounded, $|f_L'(u)|\ll u^{-2}$
for $u>0$ uniformly in $L$. Each difference is thus $O(k^{-2})$.
Dominated convergence now gives the symmetric limit \eqref{Qs}.
\end{proof}

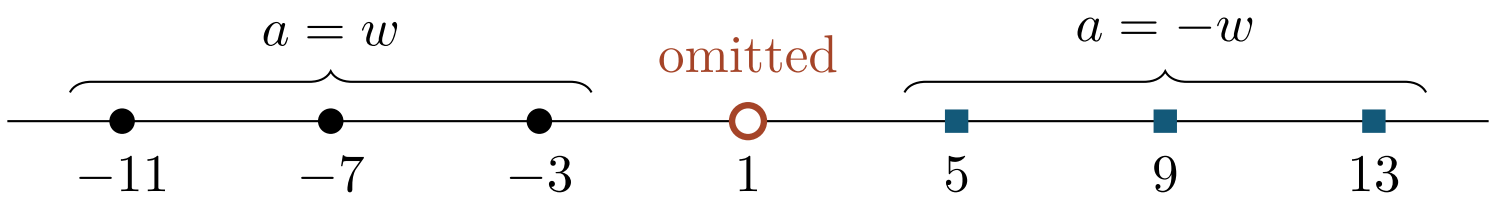
\begin{figure}[t]
\centering
\begin{tikzpicture}[x=1.38cm,y=0.76cm,font=\small]
\draw[thin] (-3.55,0)--(3.55,0);
\foreach \x/\h in {-3/-11,-2/-7,-1/-3,0/1,1/5,2/9,3/13}{
 \node[below] at (\x,-.14) {$\h$};}
\foreach \x in {-3,-2,-1}{\fill (\x,0) circle (2.4pt);}
\foreach \x in {1,2,3}{
 \draw[inkblue,fill=inkblue] (\x,0) ++(-2pt,-2pt) rectangle ++(4pt,4pt);}
\draw[very thick,inkrust,fill=white] (0,0) circle (3pt);
\draw[decorate,decoration={brace,amplitude=4pt}] (-3.25,.25)--(-.75,.25)
 node[midway,above=5pt] {$a=w$};
\draw[decorate,decoration={brace,amplitude=4pt}] (.75,.25)--(3.25,.25)
 node[midway,above=5pt] {$a=-w$};
\node[above,inkrust] at (0,.25) {omitted};
\end{tikzpicture}
\caption{The two endpoint progressions for $w=2$. Here the
horizontal coordinate is the offset $h=n-aL$. In
Figure~\ref{samples} it was the scaled color $n/L$. Dots measure offsets from $2L$ and squares
from $-2L$. Together they give $1+4\Z$ with $h=1$ omitted.
The gap corresponds to $n_0=-2L+1$. For even $b$ both sides have weight
$2^b$, so the omission contributes $-2^b$ to the limit.}\label{deleted}
\end{figure}

\begin{proposition}[Equal weights at the ends]\label{even}
Let $b$ be even and fix a residue class of $L$ modulo $4w$
with $\gcd(L,2w)>1$. If $L(1-x)\to\rho\ne0$, then
\begin{equation}\label{evenc}
 F_L=\intr a^b\gamma_a Q_D(r_a)+w^b\big(Q_D(1)-1\big)+o(1).
\end{equation}
The constant on the right is nonzero.
\end{proposition}
\begin{proof}
For $1\le |h|\le H=L^{3/5}$, Taylor expansion in \eqref{nearB} gives
$B_n^{-D}=(-1)^{aD}h^{-D}(1+O(L^{-1}+h^2/L^2))$.
The errors in the normalized numerator and in the weight are
$O(L^{-1})$ by \eqref{sine:gaussian}, \eqref{sine:profileeq} and
\eqref{W}. The tails beyond $H$ are negligible by
Lemma~\ref{sine:profile} and Gaussian decay. Thus
\[
 |F_L-I_L|\ll
 \sum_{h=1}^H\frac1{h^D}\left(\frac1L+\frac{h^2}{L^2}\right)
 \ll\frac{\log L}{L}+\frac{H^2}{L^2}=o(1).
\]
Since $\gamma_w=\gamma_{-w}=1$ and $(-w)^b=w^b$, the two ends
of \eqref{IL} contribute exactly
\[
 w^b\left(\sum_{h\equiv1\bmod 2w}\frac{\phi(h/\sqrt L)}{h^D}
                 -\phi(1/\sqrt L)\right).
\]
The subtraction accounts for the gap in Figure~\ref{deleted}.
Lemma~\ref{cot} and $\phi(0)=1$ give \eqref{evenc}.
All complete progressions together contribute $\pi^D A$ with
$A$ algebraic, since the $\gamma_a$ are roots of unity.
The limit $\pi^D A-w^b$ is nonzero by the transcendence of $\pi$.
\end{proof}

\subsection{The \texorpdfstring{$1/L$}{1/L} term for odd \texorpdfstring{$b$}{b}}

Suppose $b\ge3$ is odd, so $D$ is even. The two ends now enter
with opposite signs. For even $s\ge2$ write
\begin{align}
 R_s&=\sum_{j\ge1}\left((2wj-1)^{-s}-(2wj+1)^{-s}\right),\nonumber\\
 C_s&=\intr a^b\gamma_a Q_s(r_a)+w^b R_s .\label{Cs}
\end{align}
Since $D\ge2$, dominated convergence gives $I_L\to C_D$.
For even $s$, the cotangent formula evaluates
\[
 Q_s(1)-1=\sum_{j\ge1}\left((2wj-1)^{-s}+(2wj+1)^{-s}\right).
\]
The endpoint contribution involves their difference $R_s$.
The argument of Proposition~\ref{even} thus leaves open the
possibility that $C_D=0$.

We can prove the required lower bound without deciding whether
$C_D$ vanishes. We shall obtain an expansion of the form
\[
 F_L=C_D+\frac{\lambda}{\sqrt L}+\frac{U}{L}+o(L^{-1}),
\]
where $\lambda=0$ for $b\ge5$. If the earlier coefficients
vanish, it suffices to show that $U\ne0$.

Write $F_L-C_D=(F_L-I_L)+(I_L-C_D)$. The first difference
measures the effect of the shift, and the second measures the
effect of the Gaussian. To see where the missing
offset enters, expand $B_n^{-D}$ in \eqref{Ysum} using
\eqref{nearB}. The relevant factor is
\[
 (h+a(1-x))^{-D}
 =h^{-D}-Da(1-x)h^{-D-1}+O(L^{-2}|h|^{-D-2}).
\]
The extra factor $a$ changes $a^b$ to $a^{b+1}$. The endpoint
weights now agree, so the missing offset contributes at order
$1/L$.

\begin{lemma}[Effect of the shift]\label{variation}
For odd $b\ge3$,
\begin{equation}\label{var}
 F_L=I_L+\frac{\rho}{L}\Theta+o(L^{-1}),
\end{equation}
where
\begin{align}
 \Theta={}&\mu\intr a^b(a^2-w^2)\gamma_a Q_D(r_a)
       -D\intr a^{b+1}\gamma_a Q_{D+1}(r_a)\nonumber\\
       &{}-Dw^{b+1}\big(Q_{D+1}(1)-1\big).\label{theta}
\end{align}
In particular $\Theta=Dw^{b+1}+\pi^{D+1}A$ for some algebraic $A$.
\end{lemma}
\begin{proof}
Since $n=aL+h$ and $N^2-1=L^2-2L$, we have
$n^2-1-w^2(N^2-1)=(a^2-w^2)L^2+O(L|h|)$ for $1\le|h|\le H$.
Using $1/(N+x)-1/L=(1-x)/(L(N+x))$ in \eqref{weights} and
expanding the sine in \eqref{nearB}, we get uniformly in this range
\begin{align}
 \frac{W_n(x)}{W_n(1)}
 &=1+\mu(a^2-w^2)(1-x)+O\big(|h|/L^2\big),\label{phaseexp}\\
 B_n^{-D}&=(-1)^{aD}h^{-D}
       \left(1-\frac{Da(1-x)}{h}+O\big(h^2/L^2\big)\right).\label{Bexp}
\end{align}
Here $L/(N+x)=1+O(L^{-2})$. For the numerator,
\eqref{sine:gaussian} and \eqref{sine:profileeq} give
\[
 (Y_n/Z)^b=(-1)^{b(a+h)}a^b e^{-b\kappa h^2/L}
             +O(L^{-7/5}+h^2/L^2),
\]
since $(t+t^2)e^{-c_0t}\ll t$ for $t=h^2/L$. After multiplication by
$|h|^{-D}$, the errors and the product of the linear terms sum
to $O(L^{-7/5}+H/L^2)=o(L^{-1})$, since $D\ge2$ and
$\sum_{h=1}^H h^{2-D}\le H$. The tails beyond $H$ again decay
faster than any power of $L$. Collecting the linear terms gives
\[
 F_L-I_L=(1-x)\sum_{a=-w}^w a^b\gamma_a\sum_{h\in\mathcal H_a}
 \frac{\phi(h/\sqrt L)}{h^D}
 \left(\mu(a^2-w^2)-\frac{Da}{h}\right)+o(L^{-1}).
\]
By dominated convergence the double sum tends to its value with
$\phi$ replaced by one. The phase correction vanishes at $a=\pm w$.
The denominator correction at the two ends gives
$-Dw^{b+1}(Q_{D+1}(1)-1)$, yielding \eqref{theta}.
Since $L(1-x)\to\rho$, this proves \eqref{var}. Finally,
Lemma~\ref{cot} and $\mu/\pi\in\overline{\mathbb Q}$ show that
$\Theta-Dw^{b+1}\in\pi^{D+1}\overline{\mathbb Q}$.
\end{proof}

It remains to compute the Gaussian correction $I_L-C_D$, which
is independent of $\rho$. Write $\phi(u)=1+u^2K_0(u)$, where
$K_0$ extends smoothly to zero with $K_0(0)=-\pi z$.
In $L(I_L-C_D)$ the factor $h^2$ from this expansion
changes $h^{-D}$ to $h^{2-D}$. For $D\ge4$ this is summable. For $D=2$, that is, $b=3$,
the power is zero, so offsets across the full width of the
Gaussian can contribute.

\begin{lemma}[Effect of the Gaussian]\label{gaussexp}
If $D\ge4$ is even, then
\begin{equation}\label{largeD}
 I_L=C_D-\frac{\pi z}{L}C_{D-2}+o(L^{-1}).
\end{equation}
For $D=2$ we have
\begin{align}
 I_L&=C_2+\frac{\lambda}{\sqrt L}-\frac{\pi z}{L}w^{b-1}
       +O(L^{-3/2}),\label{smallD}\\
 \lambda&=\frac1{2w}\left(\int_{\R}K_0(u)\,du\right)
                    \intr a^b\gamma_a .\nonumber
\end{align}
\end{lemma}
\begin{proof}
In both cases, subtracting \eqref{Cs} from \eqref{IL} gives
\[
 L(I_L-C_D)=\sum_{a=-w}^{w}a^b\gamma_a
              \sum_{h\in\mathcal H_a}h^{2-D}K_0(h/\sqrt L).
\]
For $D\ge4$, boundedness of $K_0$ and summability of $|h|^{2-D}$
give $L(I_L-C_D)\to K_0(0)C_{D-2}$ by dominated convergence.
This proves \eqref{largeD}.

For $D=2$ the factor $h^{2-D}$ is one, so we must sum over the
full width of the Gaussian. Lemma~\ref{trap} applies since $K_0$
is even and $K_0,K_0',K_0''$ are $O(|u|^{-2})$ at infinity.
The interior progressions give $\lambda\sqrt L+O(L^{-1/2})$
by \eqref{whole}. The difference of the two ends gives
$w^b K_0(0)/w+O(L^{-1/2})$ by \eqref{half}. Dividing by $L$
proves \eqref{smallD}.
\end{proof}

\begin{proposition}[Noncancellation for odd \texorpdfstring{$b$}{b}]\label{odd}
Let $b\ge3$ be odd. Fix a class of $L$ modulo $4w$ with
$\gcd(L,2w)>1$, and suppose $L(1-x)\to\rho\in\R\setminus\{0\}$.
Then \eqref{goal} holds for every algebraic $\rho$. For $b=3$
it holds for every nonzero real $\rho$. For odd $b\ge5$ the
proof leaves at most one nonzero real $\rho$ undecided on this
class.
\end{proposition}
\begin{proof}
Set $\lambda=0$ when $D\ge4$. Lemmas~\ref{variation}
and~\ref{gaussexp} give
\[
 F_L=C_D+\frac{\lambda}{\sqrt L}+\frac{U}{L}+o(L^{-1}),
\]
where
\begin{equation}\label{project}
 U=\rho\Theta-\pi z B,\qquad
 B=\begin{cases}C_{D-2},&D\ge4,\\ w^{b-1},&D=2.\end{cases}
\end{equation}
If $U\ne0$, the first nonzero term gives $L^{-1}\ll|F_L|\ll1$,
even when both $C_D$ and $\lambda$ vanish.

For $D\ge4$, the endpoint sum $w^bR_{D-2}$ in $B$ poses the
same difficulty as $w^bR_D$ in $C_D$. Here we need only that $R_{D-2}$ is real.
Its contribution to $U$ is a real multiple of $z$, whereas the
missing offset contributes the real number $\rho Dw^{b+1}$.
These directions are distinct because $\Im z=-p/(2w)\ne0$
by \eqref{family}. We can therefore remove the unknown endpoint
sum while retaining the contribution of the missing offset.
Multiplying \eqref{project} by $\bar z$ and taking imaginary
parts gives
\[
 \Im(\bar z U)=\rho\Im(\bar z\Theta)-\pi|z|^2\Im B.
\]
By \eqref{Cs} and Lemma~\ref{cot}, $\Im B=\pi^{D-2}A'$ with $A'$
real algebraic. For $D=2$, $B$ is real and we take $A'=0$.
Substituting $\Theta=Dw^{b+1}+\pi^{D+1}A$ gives
\begin{equation}\label{poly}
 \Im(\bar z U)=
 \rho\big(-Dw^{b+1}\Im z+\pi^{D+1}\Im(\bar z A)\big)
 -\pi^{D-1}|z|^2 A'.
\end{equation}
For nonzero algebraic $\rho$ this is a polynomial in $\pi$ with
algebraic coefficients, since $z,A,A'$ are algebraic. Its constant
term is nonzero, so the transcendence of $\pi$ gives $U\ne0$.

For arbitrary real $\rho$, the coefficient of $\rho$ in \eqref{poly}
is nonzero by the same argument. Hence \eqref{poly} vanishes for
at most one real $\rho$. When $D=2$, $A'=0$ and this sole zero is
$\rho=0$.
\end{proof}

\begin{proof}[Proof of Theorem~\ref{main}]
Proposition~\ref{one} settles $b=1$. For $b\ge2$,
Proposition~\ref{multiple} applies when $\gcd(L,2w)=1$ and
Propositions~\ref{even} and~\ref{odd} cover the remaining residue
classes under the hypotheses of the theorem. Thus \eqref{goal}
holds on each class modulo $4w$. Since $B_N\to1$, \eqref{phases},
\eqref{sine:Z} and \eqref{sine:scale} give
\[
 \log|J_N(K;q_N(x))|=b\log|Z|+O(\log L)
 =\frac{bLV}{2\pi}+O(\log L).
\]
Multiplying by $2\pi/N$ and using $L/N\to1$ gives the limit $bV$.
For odd $b\ge5$ each class leaves at most one nonzero real $\rho$
undecided, necessarily transcendental. In \eqref{result} we have
$x=1-1/L$ and $\rho=1$.
\end{proof}

\section{Even and odd colors at winding two}\label{sec:example}

For $w=2$ and even $b$, the shift from $\zeta_N$ to $q_N^*$ restores
the rate $bV$ for even~$N$ and preserves it for odd~$N$. The parity
of $N$ still determines the power of $L$ multiplying $T^b$, where
$T=J_L(E;\zeta_L)$. Writing $\mathcal B(s)=\sum_{j\ge0}(-1)^j(2j+1)^{-s}$
for the Dirichlet beta function at $s\ge1$, we obtain
\begin{equation}\label{two}
 |J_N(K;q_N^*)|\sim
 \begin{cases}
 T^b/L,& N\ \text{even},\\[2pt]
 2^b\big(1-\mathcal B(b-1)\big)(T/L)^b,& N\ \text{odd}.
 \end{cases}
\end{equation}

If $N$ is even, $L=N+1$ is odd and exactly one of $L$ and $-L$
occurs in \eqref{colors}. Since $1-x=1/L$ and $Z\sim T/L$,
Proposition~\ref{multiple} gives $|J_N|\sim L^{b-1}(T/L)^b=T^b/L$.

If $N$ is odd, $L$ is even. All companion colors are odd, so none
is a multiple of $L$. In \eqref{evenc} the $a=0$ term vanishes.
The $a=\pm1$ terms cancel since $r_1-r_{-1}=-2L\equiv0\pmod4$
and $\gamma_1/\gamma_{-1}=e^{\pi i p c}=-1$, as $p$ and $c=2L-3$
are odd.
Only the two ends remain. As $D=b-1$ is odd, pairing positive and
negative offsets in \eqref{Qs} gives
\[
 Q_D(1)-1=-3^{-D}+5^{-D}-7^{-D}+\cdots=\mathcal B(D)-1<0.
\]
Thus $F_L\to2^b(\mathcal B(D)-1)$, proving the second line of
\eqref{two} by \eqref{phases} and $B_N\to1$.

For $b=2$, \eqref{cotder} gives $\mathcal B(1)=\pi/4$.
For odd $N$, the completed endpoint progression contributes
$\pi$ to the limit of $F_L$. Removing $h=1$ subtracts $4$,
so $F_L\to\pi-4$ and $|F_L|\to4-\pi$. Thus $|J_N|$ grows
as $T^2/L$ for even $N$ and as $(4-\pi)T^2/L^2$ for odd $N$.
Both rates tend to $2V$ since $\log L=o(N)$.

\begin{table}[htbp]
\centering
\caption{Direct evaluation of \eqref{hab} and \eqref{cable} at
$q_N^*$ for $(p,w)=(1,2)$. We take $M=T^b/L$ for even $N$ and
$M=(T/L)^b$ for odd $N$. The last column gives the limit of
$|J_N|/M$ for the given parity of $N$, as predicted by
\eqref{two}. The rate in the third column tends to $bV$ for
both parities. Calculations at 45 and 80 decimal digits agree
to the precision shown.}\label{tab}
\small
\begin{tabular}{rrrrr}
\toprule
$b$ & $N$ & $\rate_N(K;q_N^*)$ & $|J_N|/M$ & Limit of $|J_N|/M$\\
\midrule
2 & 99 & 4.307601 & 0.445633 & 0.858407\\
2 & 100 & 4.646904 & 1.006419 & 1\phantom{.000000}\\
\addlinespace
2 & 199 & 4.216562 & 0.647441 & 0.858407\\
2 & 200 & 4.396177 & 0.999285 & 1\phantom{.000000}\\
\addlinespace
2 & 399 & 4.151203 & 0.752330 & 0.858407\\
2 & 400 & 4.249629 & 0.999505 & 1\phantom{.000000}\\
\addlinespace
20 & 399 & 41.515716 & 0.073400 & 0.000902\\
20 & 400 & 43.343524 & 0.986099 & 1\phantom{.000000}\\
\bottomrule
\end{tabular}
\end{table}

The last two rows of Table~\ref{tab}\footnote{The absolute values
in Table~\ref{tab} cannot distinguish the two sign conventions
for the weight exponents, since reversing the signs conjugates
$J_N$. To check the convention in \eqref{weights}, take $p=1$
and $w=b=N=2$. At $q=e^{3\pi i/4}$ the colors $-1,3$ have
weights $q^{-3/2},q^{-1/2}$. Substituting
$J_3(E;q)=5+2\sqrt2$ in \eqref{cable} gives
$J_2(K;q)=-3-6\sqrt2+i(16+10\sqrt2)$.}
illustrate how slowly a prefactor can approach its limit.
For $b=20$, the alternating series gives
\[
 2^{20}(3^{-19}-5^{-19})<2^{20}(1-\mathcal B(19))<2^{20}3^{-19}.
\]
At $N=399$ the ratio $|J_N|/M$ is about $81.36$ times its limit.
Yet replacing this ratio by its limit would lower the logarithmic
rate by only $(2\pi/399)\log 81.36\approx0.0693$.

Theorem~\ref{main} recovers the full volume at $q_N^*$ for all
of Hang's counterexamples \cite{Hang}. For other companions the
proof suggests two separate questions. Can one estimate the
colored Jones polynomial uniformly over the companion colors in
\eqref{colors}? If so, how much of the resulting growth survives
cancellation in \eqref{cable}? Whether the shifted limit equals
$\VJ(K)$ for every knot remains open.

\medskip\medskip
\noindent\textbf{Acknowledgments.} I would like to thank Dmitry Noshchenko for suggesting to look into the volume conjecture. After this work was finalised, I learnt of Vishnu Jejjala's work on the same problem. I thank him for sharing his results and comparisons of our works before announcement. This work has been supported by the Polish National Science Centre through Sonata grant (2022/47/D/ST2/02058). This work was also supported in part by a grant of access to OpenAI models through the ChatGPT for Academic Researchers program.

\noindent\textbf{Use of generative AI.} LLMs were used to develop and check the mathematical arguments, search the literature, write and run numerical checks, and draft the manuscript.

\end{document}